\documentclass[11pt]{amsart}
\usepackage[margin=2.2cm]{geometry}
\usepackage{amsmath,amssymb,amsthm}
\usepackage{enumitem,booktabs,tikz}
\usepackage[colorlinks=true,linkcolor=blue,citecolor=blue,urlcolor=blue]{hyperref}
\newtheorem{theorem}{Theorem}[section]
\newtheorem{proposition}[theorem]{Proposition}
\newtheorem{corollary}[theorem]{Corollary}
\newtheorem{lemma}[theorem]{Lemma}
\newtheorem{conjecture}[theorem]{Conjecture}
\theoremstyle{definition}
\newtheorem{definition}[theorem]{Definition}
\newtheorem{remark}[theorem]{Remark}
\numberwithin{equation}{section}
\newcommand{\OA}[1]{\hat O_{A_{#1}}}
\newcommand{\OB}[1]{\hat O_{B_{#1}}}
\newcommand{\cA}{\mathcal A}
\newcommand{\cK}{\mathcal K}
\newcommand{\cG}{\mathcal G}
\newcommand{\bbk}{\Bbbk}
\newcommand{\hq}{(q^{1/2}-q^{-1/2})}
\newlength{\lhswd}%
\newcommand{\lhs}[1]{\makebox[\lhswd][r]{$#1$}}%
\newcommand{\gtwo}{%
\draw[thick] (0,0) ellipse (3.6 and 1.45);
\foreach \x in {-1.65,1.65} {
\draw[thick] (\x-0.75,0.08) .. controls (\x-0.35,-0.28) and (\x+0.35,-0.28) .. (\x+0.75,0.08);
\draw[thick] (\x-0.6,-0.04) .. controls (\x-0.3,0.17) and (\x+0.3,0.17) .. (\x+0.6,-0.04);}}
\newcommand{\mer}[3]{%
\draw[#1] ({#2-#3},0.03) arc[start angle=180,end angle=360,x radius=#3,y radius=0.22];
\draw[#1,dashed] ({#2+#3},0.03) arc[start angle=0,end angle=180,x radius=#3,y radius=0.22];}
\newcommand{\Aone}[1]{\mer{#1}{-3.0}{0.6}}
\newcommand{\Atwo}[1]{\mer{#1}{3.0}{0.6}}
\newcommand{\Athree}[1]{\mer{#1}{0}{0.9}}
\newcommand{\Bonethree}[1]{\draw[#1] (-1.65,0) ellipse (1.05 and 0.62);}
\newcommand{\Btwothree}[1]{\draw[#1] (1.65,0) ellipse (1.05 and 0.62);}
\newcommand{\Bonetwo}[1]{\draw[#1] (0,0) ellipse (3.25 and 1.17);}
\newcommand{\Cwaist}[1]{\draw[#1] (0,1.45) arc[start angle=90,end angle=-90,x radius=0.2,y radius=1.45];
\draw[#1,dashed] (0,-1.45) arc[start angle=270,end angle=90,x radius=0.2,y radius=1.45];}
\tikzset{cA/.style={very thick,red!75!black},cB/.style={very thick,blue!75!black},cC/.style={very thick,green!45!black},
cut/.style={line width=2.4pt,black}}
\newcommand{\lAone}{\node[red!75!black] at (-4.2,0.05) {$A_1$};}
\newcommand{\lAtwo}{\node[red!75!black] at (4.2,0.05) {$A_2$};}
\newcommand{\lAthree}[1]{\node[red!75!black] at (#1,-0.5) {$A_3$};}
\newcommand{\lBonethree}{\node[blue!75!black] at (-1.65,1.02) {$B_{13}$};}
\newcommand{\lBtwothree}{\node[blue!75!black] at (1.65,1.02) {$B_{23}$};}
\newcommand{\lBonetwo}{\node[blue!75!black] at (0,0.78) {$B_{12}$};}
\newcommand{\piece}[2]{\makebox[0.25\linewidth]{\begin{tikzpicture}[scale=0.45,font=\scriptsize]
\useasboundingbox (-4.6,-2.4) rectangle (4.6,2.1);%
\gtwo #1 \node[font=\footnotesize] at (0,-2.05) {#2};\end{tikzpicture}}}

\title{A presentation of the genus two DAHA by tori and spheres}
\author{Daniil Sarafannikov}\thanks{Qiuzhen College, Tsinghua University, Beijing, China. \textit{Email:} \texttt{sardanis123@gmail.com}}
\date{}

\begin{document}

\begin{abstract}
The genus two spherical double affine Hecke algebra of Arthamonov and Shakirov is generated by six difference operators. We prove that for generic parameters it is presented by twenty-five relations on one-holed tori and four-holed spheres: commutations of disjoint curves, cubic relations of six tori, and two Askey--Wilson relations for each of two spheres, a sphere and its dual. The proof is computer-assisted, with exact computations. Terwilliger's universal Askey--Wilson algebra maps to each piece, giving candidates for the maps sought by Cooke and Samuelson. The dual sphere acts on polynomials by Leonard pairs of $q$-Racah type.
\end{abstract}

\maketitle

\section{Introduction}\label{sec:intro}

The spherical double affine Hecke algebra (DAHA) of type $A_1$, introduced by Cherednik (see \cite{Cher}), is generated in
its polynomial representation by two operators: multiplication by $x+x^{-1}$ and the Macdonald operator. Geometrically,
they correspond to the two cycles of a torus, and $SL(2,\mathbb Z)$ acts by outer automorphisms \cite[\S1]{AS}. Arthamonov and
Shakirov defined a genus two analogue $\cA_{q,t_{AS}}$. It is generated by the operators $\OB{ij}$ of multiplication by
$X_k+X_k^{-1}$, for $\{i,j,k\}=\{1,2,3\}$, and by three commuting $q$-difference operators $\OA1,\OA2,\OA3$, the genus
two Macdonald operators. As in genus one, each
generator corresponds to a curve on the closed genus two surface $\Sigma_2$ (Figure~\ref{fig:intro}), and the mapping
class group of $\Sigma_2$ acts on $\cA_{q,t_{AS}}$ by automorphisms \cite[Def.~10, \S4]{AS}. We write $\cA_{q,t}$ for
$\cA_{q,t_{AS}}$ with $t^2=t_{AS}$, where $t_{AS}$ is also the $t$ of Cooke and Samuelson. At $t=q^{1/2}$ ($t_{AS}=q$),
the algebra $\cA_{q,t}$ is isomorphic to the Kauffman bracket skein algebra of $\Sigma_2$ \cite[Cor.~5.11]{CS}.

\begin{figure}[ht]
\begin{minipage}[c]{0.42\linewidth}\centering
\begin{tikzpicture}[scale=0.72,font=\footnotesize]
\gtwo
\Aone{cA} \Atwo{cA} \Athree{cA} \Bonethree{cB} \Btwothree{cB} \Bonetwo{cB}
\node[red!75!black] at (-4.0,0.05) {$A_1$}; \node[red!75!black] at (0.55,-0.45) {$A_3$}; \node[red!75!black] at (4.0,0.05) {$A_2$};
\node[blue!75!black] at (-1.65,0.42) {$B_{13}$}; \node[blue!75!black] at (1.65,0.42) {$B_{23}$};
\node[blue!75!black] at (-0.8,0.9) {$B_{12}$};
\end{tikzpicture}
\end{minipage}\hfill
\begin{minipage}[c]{0.54\linewidth}
\refstepcounter{figure}\label{fig:intro}
{\small Figure~\thefigure. The six curves on $\Sigma_2$ (dashed: on the back), after \cite[Fig.~1]{AS} with indices $2$
and $3$ exchanged. The operators $\OA k$ and $\OB{ij}$ correspond to the curves $A_k$ and $B_{ij}$.\par}
\end{minipage}
\end{figure}

Arthamonov presented $\cA_{q,t_{AS}}$ by the six generators, nine $q$-commutators, and $106$ relations,
found by an extensive calculation \cite[Def.~1, \S1.3]{Ar}. His relations are not organised by subsurfaces of $\Sigma_2$.
It is natural to ask for a presentation in which each relation involves
only the curves on a small subsurface.

Results of this kind are known in related settings. For mapping class groups, Luo \cite{Luo} gave a presentation by
Dehn twists with relations on one-holed tori and four-holed spheres. He derived the chain relation of a two-holed torus
from a lantern relation and one-holed torus relations. For skein algebras, Chen showed that with $q+q^{-1}$ invertible,
subsurface relations of degree at most six generate all relations \cite{Chen1}, and presented the skein algebra
of $\Sigma_2$ by $15$ generators \cite[Thms.~1.1, 1.3]{Chen2}.

For $\cA_{q,t_{AS}}$ the natural pieces are again one-holed tori and four-holed spheres, the surfaces of the rank-one
DAHAs: type $A_1$ for the torus and $(C_1^\vee,C_1)$ for the sphere \cite{Sa,NS}. The latter acts by
the Askey--Wilson operator \cite{AW}. Koornwinder described the spherical subalgebra of this DAHA via Zhedanov's
Askey--Wilson algebra $AW(3)$ \cite{Zh,Ko1,Ko2}, whose relations we call the Zhedanov relations. Terwilliger's universal
Askey--Wilson algebra is a central extension of $AW(3)$ \cite{TeU}.

The same pieces appear at $t=q^{1/2}$. Cooke and Samuelson showed that the skein algebra
of $\Sigma_2$ is generated by those of two one-holed tori and one four-holed sphere, each of which receives a map from
Terwilliger's algebra \cite[Cor.~2.19, Remark~2.30]{CS}. They asked whether these maps deform to maps into $\cA_{q,t_{AS}}$ and how its
polynomial representation decomposes over their images. Hikami \cite[Thm.~5.2]{Hi1} represented the skein
algebra of $\Sigma_2$ by difference operators built from rank-one DAHAs, and listed subsurface relations and one
mixed relation without a proof of completeness \cite[Prop.~5.1]{Hi1}.

We show that for generic $t$ the algebra $\cA_{q,t}$ is presented by $25$ relations on one-holed tori and four-holed
spheres (Theorem~\ref{thm:main}). The evident pieces are the six tori around pairs of curves that meet once and the spheres
$\mathbb S_{ij}$ cut out by $B_{ik}$ and $B_{jk}$. They do not suffice: each of their relations contains at most two of the
three Macdonald operators, and such relations do not present $\cA_{q,t}$ for any $t\ne0$
(Proposition~\ref{prop:notpieces}). The missing piece is the dual sphere $\mathbb S^\vee_{12}$, cut out by $A_1$ and
$A_2$ (Figure~\ref{fig:pieces}). It is the image of $\mathbb S_{12}$ under a mapping class of \cite{AS} that exchanges
the curves $A_1,A_2,A_3$ with $B_{23},B_{13},B_{12}$. Its relations contain all three Macdonald operators. The
resulting presentation is of the same kind as Luo's, and its proof also derives relations of two-holed tori from those
of tori and spheres.

\emph{The statement.} Throughout, $\{i,j,k\}=\{1,2,3\}$, $B_{ji}=B_{ij}$ and $\OB{ji}=\OB{ij}$. \emph{Generic $t$} means that the ground field is
$\bbk=\mathbb C(q^{1/4},t^{1/2})$ with $q$ and $t$ independent indeterminates. A statement \emph{for every $t\ne0$} holds for
any non-zero $t$ in a field containing $\mathbb C(q^{1/4})$, such as $t=q^{1/2}$, with that field in place
of~$\bbk$. The algebra $\cA_{q,t}$ acts on the Laurent polynomials in $X_1,X_2,X_3$ invariant under each
$X_l\mapsto X_l^{-1}$. It is generated by the $\OB{ij}$ and the $\OA k$ of \eqref{eq:OA}, which shift $X_i$ and $X_j$. We write $[2]=q^{1/2}+q^{-1/2}$, $\theta=q^{1/2}t^{-1}+q^{-1/2}t$,
$[M,N]=MN-NM$ and, for $m\in\mathbb Z$, $[M,N]_{q^m}=(q^{m/4}MN-q^{-m/4}NM)/(q^{1/2}-q^{-1/2})$ \cite[(6)]{Ar}, with
$[M,N]_q=[M,N]_{q^1}$. The \emph{Casimir} of $M$ and $N$ is
\begin{equation}\label{eq:OmegaMN}
\Omega(M,N)=-q^{1/4}NM[N,M]_q+q^{1/2}N^2+q^{-1/2}M^2+q^{1/2}[N,M]_q^2 .
\end{equation}
If $M$ and $N$ satisfy the cubic relations (ii) below, then $\Omega(M,N)$ commutes with them, and $[2]-\Omega(M,N)$
corresponds to the boundary of the one-holed torus around their curves (\S\ref{ssec:torus}). We write
$\langle M,N\rangle$ for the subalgebra generated by $M$ and $N$. The tori $\langle\OA i,\OB{ik}\rangle$ and
$\langle\OA j,\OB{jk}\rangle$ have the same boundary, the separating curve $C_{ij}$ (Figure~\ref{fig:pieces}). The
operator $L$ of the theorem corresponds to $C_{12}$ up to sign.

\begin{figure}[t]
\centering
\piece{\Aone{cA} \Bonethree{cB} \lAone \lBonethree}{$\langle\OA1,\OB{13}\rangle$}%
\piece{\Aone{cA} \Bonetwo{cB} \lAone \lBonetwo}{$\langle\OA1,\OB{12}\rangle$}%
\piece{\Atwo{cA} \Bonetwo{cB} \lAtwo \lBonetwo}{$\langle\OA2,\OB{12}\rangle$}%
\piece{\Bonetwo{cB} \Cwaist{cC} \Bonethree{cut} \Btwothree{cut} \node[blue!75!black,font=\tiny] at (-0.7,0.81) {$B_{12}$};
\node[font=\tiny] at (-1.65,0.4) {$B_{13}$}; \node[font=\tiny] at (1.65,0.4) {$B_{23}$};
\node[green!45!black] at (0,1.8) {$C_{12}$};}{$\mathbb S_{12}$}\\[4pt]
\piece{\Atwo{cA} \Btwothree{cB} \lAtwo \lBtwothree}{$\langle\OA2,\OB{23}\rangle$}%
\piece{\Athree{cA} \Btwothree{cB} \lAthree{-0.6} \lBtwothree}{$\langle\OA3,\OB{23}\rangle$}%
\piece{\Athree{cA} \Bonethree{cB} \lAthree{0.6} \lBonethree}{$\langle\OA3,\OB{13}\rangle$}%
\piece{\Athree{cA} \Cwaist{cC} \Aone{cut} \Atwo{cut} \lAthree{0.75}
\node at (-4.2,0.05) {$A_1$}; \node at (4.2,0.05) {$A_2$}; \node[green!45!black] at (0,1.8) {$C_{12}$};}{$\mathbb S^\vee_{12}$}
\refstepcounter{figure}\label{fig:pieces}

{\small Figure~\thefigure. The pieces of Theorem~\ref{thm:main} (dashed: on the back). The first three columns show the six
tori. The tori in each column share a boundary curve: $C_{12}$, $C_{13}$, $C_{23}$ from left to right.
The last column shows the spheres, cut out by the thick black curves, and the curve $C_{12}$. The mapping class $I^3$ of \S\ref{ssec:dual} maps
the first row to the second.\par}
\end{figure}

\enlargethispage{2\baselineskip}%
\begin{theorem}\label{thm:main}
For generic $t$, the $\bbk$-algebra with generators $\OA1,\OA2,\OA3,\OB{12},\OB{13},\OB{23}$ and the following $25$ relations,
where $L=\Omega(\OA1,\OB{13})-[2]$, maps isomorphically onto $\cA_{q,t}$ by sending each generator to the operator of the same
name.
\begin{itemize}[leftmargin=2.9em,labelwidth=2.5em,labelsep=0.4em,align=left,itemsep=2pt,topsep=3pt]
\item[(i)] The $9$ commutations of disjoint curves: $[\OA i,\OA j]=0$, $[\OB{ij},\OB{ik}]=0$ and $[\OA k,\OB{ij}]=0$.
\item[(ii)] The $12$ cubic relations of the six one-holed tori $\langle\OA i,\OB{ik}\rangle$: for
$(M,N)=(\OA i,\OB{ik})$ and for $(M,N)=(\OB{ik},\OA i)$, \mbox{$M^2N-[2]MNM+NM^2=-\hq^2N$}.
\settowidth{\lhswd}{$[\OB{12},[\OB{12},L]_{q^2}]_{q^{-2}}$}
\item[] The two Zhedanov relations of the four-holed sphere $\mathbb S_{12}$:
\item[(iii)] \lhs{[\OB{12},[\OB{12},L]_{q^2}]_{q^{-2}}}${}=-[2]^2L-\theta\,\OB{13}\OB{23}\OB{12}+[2]\bigl(\OB{13}^2+\OB{23}^2+\theta^2-4\bigr)$,
\item[(iii$'$)] \lhs{[L,[L,\OB{12}]_{q^2}]_{q^{-2}}}${}=-[2]^2\OB{12}-\theta\,\OB{13}\OB{23}L+[2]\,\theta\,\OB{13}\OB{23}$.
\item[] The two Zhedanov relations of the dual sphere $\mathbb S^\vee_{12}$:
\item[(iv)] \lhs{[\OA3,[\OA3,L]_{q^2}]_{q^{-2}}}${}=-[2]^2L-\theta\,\OA1\OA2\OA3+[2]\bigl(\OA1^2+\OA2^2+\theta^2-4\bigr)$,
\item[(iv$'$)] \lhs{[L,[L,\OA3]_{q^2}]_{q^{-2}}}${}=-[2]^2\OA3-\theta\,\OA1\OA2L+[2]\,\theta\,\OA1\OA2$.
\end{itemize}
\end{theorem}

The proof rests on Arthamonov's presentation \cite[Thm.~39]{Ar} and on exact Gröbner basis computations. It does not
cover $t=q^{1/2}$, the case of the skein algebra, where the question is open (\S\ref{ssec:conj}).

\emph{Further results.} The two tori with boundary $C_{ij}$ have the same Casimir $\Omega_{ij}$, and
$L_{ij}=\Omega_{ij}-[2]$ is the Askey--Wilson operator in $X_k$ with parameters $tX_i^{\pm1}X_j^{\pm1}$. In particular, the $L$ of
Theorem~\ref{thm:main} acts as $L_{12}$. The operator $L_{ij}$ satisfies the Zhedanov relations with $\OB{ij}$
(Theorem~\ref{thm:casimir}) and with $\OA k$ (Theorem~\ref{thm:dual}). These are the relations of the spheres
$\mathbb S_{ij}$ and $\mathbb S^\vee_{ij}$. Neither sphere can be omitted from Theorem~\ref{thm:main}
(Remark~\ref{rem:noomit}), but we conjecture that the second Zhedanov relation of each sphere is redundant: the $23$ relations
without (iii$'$) and (iv$'$) should still present $\cA_{q,t}$, as computations modulo two primes suggest.

For every $t\ne0$, Terwilliger's algebra maps to each torus and to each of these spheres (Proposition~\ref{prop:delta}).
For generic $t$ the images for the two tori at $C_{12}$ and for $\mathbb S^\vee_{12}$ together generate $\cA_{q,t}$
(Corollary~\ref{cor:gen}). These maps are candidates for those sought by Cooke and Samuelson, though we do not compare them with theirs.
Finally, for generic $t$, the operators $\OA k$ and $\Omega_{ij}$ form a Leonard pair on each joint eigenspace of $\OA i$ and
$\OA j$ in the polynomial representation, with eigenbases related by $q$-Racah polynomials (Theorem~\ref{thm:leonard}).

\emph{Organisation.} Section~\ref{sec:rank1} treats the rank-one pieces, Section~\ref{sec:aqt} recalls $\cA_{q,t}$ and
Arthamonov's presentation, and Section~\ref{sec:pieces} proves the results on tori and spheres. Section~\ref{sec:pres}
proves Theorem~\ref{thm:main} in two computer-assisted steps. First, Arthamonov's relations follow from (i), (ii), (iii)
and six relations of two-holed tori. Then each of these six follows from the commutations, the tori and one sphere.

\emph{AI statement.}
The computations, scripts and most of the text were produced with the help of the AI system Claude (Anthropic). The author
directed the work, checked the entire text, reviewed all proofs and scripts, and takes full responsibility for all content.
Each statement was also checked against its cited sources in AI verification passes separate from those that drafted the text.
The computer-assisted part of the proof of Theorem~\ref{thm:main} consists solely of exact Gröbner basis reductions.
Section~\ref{sec:comp} describes the scripts and the checks of their input against other transcriptions: every check
there includes a control that must fail, and results modulo primes are stated only as evidence.

\section{The rank-one pieces}\label{sec:rank1}

The one-holed torus and the four-holed sphere (Figure~\ref{fig:rank1}) receive maps from Terwilliger's algebra, which we recall first.

\emph{Terwilliger's algebra.} The universal Askey--Wilson algebra of \cite[Def.~1.2]{TeU} depends on a parameter whose
fourth power is not $1$. We use $q^{1/4}$ for the torus and $q^{1/2}$ for the sphere. In our notation,
$\Delta_{q^{1/4}}$ is generated by $A,B,C$
(unrelated to the curves), and its relations say that the three elements
\begin{equation}\label{eq:delta}
A+[B,C]_q,\qquad B+[C,A]_q,\qquad C+[A,B]_q
\end{equation}
are central. The algebra $\Delta_{q^{1/2}}$ is the same with $[\,\cdot\,,\cdot\,]_{q^2}/[2]$ in place of $[\,\cdot\,,\cdot\,]_q$.
Terwilliger's central elements $\alpha,\beta,\gamma$ are the elements \eqref{eq:delta} multiplied by
$q^{1/4}+q^{-1/4}$, and in $\Delta_{q^{1/2}}$ the analogues of \eqref{eq:delta} multiplied by $[2]$.

\begin{figure}[ht]
\begin{minipage}[c]{0.4\linewidth}\centering
\begin{tikzpicture}[scale=1.75,font=\footnotesize]
\draw[gray] (0,0) rectangle (1,1);
\draw[gray,->,>=stealth] (0.62,0) -- (0.72,0); \draw[gray,->,>=stealth] (0.62,1) -- (0.72,1);
\draw[gray,->>,>=stealth] (0,0.66) -- (0,0.76); \draw[gray,->>,>=stealth] (1,0.66) -- (1,0.76);
\foreach \x/\y/\s in {0/0/0,1/0/90,1/1/180,0/1/270} {\fill[white] (\x,\y) circle (0.17);
\draw[line width=1.6pt] (\x,\y) ++(\s:0.17) arc[start angle=\s,end angle=\s+90,radius=0.17];}
\draw[red!75!black,very thick] (0.38,0) -- (0.38,1);
\draw[blue!75!black,very thick] (0,0.38) -- (1,0.38);
\draw[violet,thick] (0,0.58) -- (0.42,1); \draw[violet,thick] (0.42,0) -- (1,0.58);
\node[red!75!black] at (0.3,1.16) {$\hat O_A$}; \node[blue!75!black] at (1.2,0.38) {$\hat O_B$};
\node[violet] at (0.86,0.6) {$c$}; \node at (0.3,0.12) {$\Omega$};
\node at (0.5,-0.2) {(a)};
\end{tikzpicture}\hfill
\begin{tikzpicture}[scale=0.75,font=\footnotesize]
\foreach \y in {0.6,-0.8} {\draw[line width=1.5pt] (-0.9,\y) circle (0.2); \draw[line width=1.5pt] (1.0,\y) circle (0.2);}
\draw[green!45!black,very thick] (-0.9,-0.1) ellipse (0.55 and 1.25);
\draw[blue!75!black,very thick] (0.1,0.6) ellipse (1.35 and 0.45);
\node[blue!75!black] at (0.55,1.25) {$\chi$}; \node[green!45!black] at (-0.9,-1.6) {$L$};
\node at (0.1,-1.85) {(b)};
\end{tikzpicture}
\end{minipage}\hfill
\begin{minipage}[c]{0.56\linewidth}
\refstepcounter{figure}\label{fig:rank1}
{\small Figure~\thefigure. The rank-one pieces. (a) The one-holed torus (a square with opposite sides identified and
corners removed), with $\Omega$ on the thick boundary and the curves of $\hat O_A$, $\hat O_B$, $c$. (b) The four-holed
sphere (thick: the boundary) with the curves of $\chi$ and $L$. They meet twice, and each separates the boundary
circles in pairs.\par}
\end{minipage}
\end{figure}

\subsection{The one-holed torus}\label{ssec:torus}

\begin{definition}\label{def:torus}
Let $\mathbb T$ be the $\bbk$-algebra generated by $\hat O_A$, $\hat O_B$, $c$ subject to
\begin{equation}\label{eq:torus}
[\hat O_B,\hat O_A]_q=c,\qquad [\hat O_A,c]_q=\hat O_B,\qquad [c,\hat O_B]_q=\hat O_A .
\end{equation}
Its \emph{Casimir} is $\Omega=-q^{1/4}\hat O_B\hat O_Ac+q^{1/2}\hat O_B^2+q^{-1/2}\hat O_A^2+q^{1/2}c^2$.
\end{definition}

This is the presentation of the skein algebra of the one-holed torus by Bullock and Przytycki \cite[Thm.~2.1]{BP}, with
their $A=q^{1/4}$ and $(x_1,x_2,x_3)=(\hat O_B,\hat O_A,c)$. The three generators correspond to curves that meet pairwise
once, and the boundary curve corresponds to $[2]-\Omega$ \cite[(2.2)]{BP}.

\begin{lemma}\label{lem:terwtorus}
The assignment $A\mapsto\hat O_B$, $B\mapsto\hat O_A$, $C\mapsto -c$ extends to a surjective homomorphism $\Delta_{q^{1/4}}\to\mathbb T$, whose
kernel is the ideal generated by $\alpha,\beta,\gamma$. It maps the Casimir element of \cite[Lemma~6.1]{TeU} to $\Omega$.
\end{lemma}
\begin{proof}
The elements \eqref{eq:delta} go to $\hat O_B-[\hat O_A,c]_q$, $\hat O_A-[c,\hat O_B]_q$ and $-c+[\hat O_B,\hat O_A]_q$, which
vanish in $\mathbb T$. Thus the assignment extends to a surjective homomorphism killing $\alpha,\beta,\gamma$. Conversely, in the
quotient of $\Delta_{q^{1/4}}$ by $\alpha,\beta,\gamma$, the elements \eqref{eq:delta} vanish, giving
\eqref{eq:torus} for $B$, $A$, $-C$ in place of $\hat O_A$, $\hat O_B$, $c$. Hence $\hat O_A\mapsto B$, $\hat O_B\mapsto A$, $c\mapsto-C$ defines a
homomorphism from $\mathbb T$ to this quotient, and the two maps are mutually inverse on generators. Modulo $\alpha,\beta,\gamma$ the Casimir element is
$q^{1/4}ABC+q^{1/2}A^2+q^{-1/2}B^2+q^{1/2}C^2$, which goes to $\Omega$.
\end{proof}

\begin{proposition}\label{prop:torus}
The following hold in $\mathbb T$.
\begin{enumerate}[label=(\alph*),leftmargin=1.9em,itemsep=1pt]
\item $\mathbb T$ is generated by $\hat O_A,\hat O_B$ and is presented by them with the two cubic relations
\begin{equation}\label{eq:cubic}
[\hat O_A,[\hat O_B,\hat O_A]_q]_q=\hat O_B,\qquad [[\hat O_B,\hat O_A]_q,\hat O_B]_q=\hat O_A,
\end{equation}
that is, $\hat O_A^2\hat O_B-[2]\hat O_A\hat O_B\hat O_A+\hat O_B\hat O_A^2=-\hq^2\hat O_B$ and its image under
$\hat O_A\leftrightarrow\hat O_B$.
\item $\Omega$ is central in $\mathbb T$.
\item $\Omega=-q^{1/4}\hat O_A\hat O_B[\hat O_A,\hat O_B]_q+q^{1/2}\hat O_A^2+q^{-1/2}\hat O_B^2+q^{1/2}[\hat O_A,\hat O_B]_q^2$.
\end{enumerate}
\end{proposition}
\begin{proof}
(a) Substituting $c$ from the first relation of \eqref{eq:torus} into the other two gives the cubic relations, whose brackets
expand to the second form.

(b) By Lemma~\ref{lem:terwtorus} this is the centrality of Terwilliger's Casimir element \cite[Thm.~6.2]{TeU}.

(c) We use the automorphism of $\Delta_{q^{1/4}}$ from \cite[Thms.~3.1, 6.4]{TeU}. It exchanges $A$ with $B$ and
$\alpha$ with $\beta$, sends $C$
to $C+(AB-BA)/(q^{1/4}-q^{-1/4})$, and fixes $\gamma$ and the Casimir element. By
Lemma~\ref{lem:terwtorus} it induces an automorphism of $\mathbb T$ exchanging $\hat O_A$ and $\hat O_B$, fixing $\Omega$
and sending $c=[\hat O_B,\hat O_A]_q$ to
\[
c-\frac{\hat O_B\hat O_A-\hat O_A\hat O_B}{q^{1/4}-q^{-1/4}}=[\hat O_A,\hat O_B]_q .
\]
Applying this automorphism to the definition of $\Omega$ gives (c).
\end{proof}

\emph{Tori in other algebras.} By Proposition~\ref{prop:torus}(a), elements $M,N$ of an algebra that satisfy the cubic relations define a homomorphism
from $\mathbb T$ given by $\hat O_A\mapsto M$, $\hat O_B\mapsto N$, $c\mapsto[N,M]_q$. It maps $\Omega$ to $\Omega(M,N)$ of
\eqref{eq:OmegaMN}, which therefore commutes with $M$ and $N$. It also maps the right side of (c) to $\Omega(N,M)$, so
$\Omega(M,N)=\Omega(N,M)$.

\subsection{The four-holed sphere}\label{ssec:sphere}

The spheres inside $\cA_{q,t}$ satisfy the relations of Zhedanov's algebra $AW(3)$ \cite{Zh} with non-scalar
coefficients. We write them in the explicit form of Koornwinder \cite[(2.1), (2.2), (2.4)]{Ko1}, renormalised as in the
proof of Lemma~\ref{lem:zhed}. Let
$\kappa\in\bbk^\times$ and let $e_1,e_2,e_3$ be commuting elements of an algebra. They stand for the elementary
symmetric functions of four parameters whose product is $q\kappa^2$. Elements $\chi$, $L$ commuting with
$e_1,e_2,e_3$ satisfy the \emph{Zhedanov relations} if
\begin{equation}\label{eq:zhed}
\begin{aligned}\relax
[\chi,[\chi,L]_{q^2}]_{q^{-2}}&=-[2]^2L-\kappa^{-1}(e_1+q^{-1}e_3)\,\chi+[2]\,q^{-1/2}\kappa^{-1}(e_2+q+\kappa^2),\\
[L,[L,\chi]_{q^2}]_{q^{-2}}&=-[2]^2\chi-\kappa^{-1}(e_1+q^{-1}e_3)\,L+[2]\,q^{-1/2}(e_1+\kappa^{-2}e_3).
\end{aligned}
\end{equation}
Multiplied by $\hq^2$, the left sides are $\chi^2L-(q+q^{-1})\chi L\chi+L\chi^2$ and $L^2\chi-(q+q^{-1})L\chi L+\chi L^2$.

\emph{The Askey--Wilson operator.} Let $\delta^{\pm1}$ act on functions of $X$ by $X\mapsto q^{\pm1/2}X$, and put
$\chi=X+X^{-1}$, $e_4=q\kappa^2$. The operator
\begin{equation}\label{eq:L}
L=\sum_{b=\pm1}\frac{1-e_1X^b+e_2X^{2b}-e_3X^{3b}+e_4X^{4b}}{\kappa(1-X^{2b})(1-qX^{2b})}\,(\delta^{2b}-1)+\kappa+\kappa^{-1}
\end{equation}
is the Askey--Wilson operator \cite{AW}, up to normalisation. More precisely, with $\kappa=k_0k_1$, $x=X$ and
$\tau(\pm1)=\delta^{\pm2}$,
it is the operator $(Y+Y^{-1})_{\mathrm{sym}}$ of \cite[Prop.~5.8]{NS} when $e_1,\dots,e_4$ are the elementary symmetric
functions of the four parameters of \cite[5.7]{NS}, whose product is $qk_0^2k_1^2=e_4$.

\begin{lemma}\label{lem:zhed}
Let $\kappa\in\bbk^\times$ and let $e_1,e_2,e_3$ be independent commutative variables over $\bbk$. Then $L$ maps the polynomial ring
$\bbk[e_1,e_2,e_3][\chi]$ into itself, and $\chi$ and $L$, as $\bbk[e_1,e_2,e_3]$-linear operators on it, satisfy \eqref{eq:zhed}.
\end{lemma}
\begin{proof}
This is Koornwinder's explicit form of the representation of $AW(3)$ by the Askey--Wilson operator \cite[\S2]{Ko1}, in
a different normalisation. Let $e_1,\dots,e_4$ be the elementary symmetric functions of his parameters $a,b,c,d$, and
$\kappa$ a square root of $abcd/q$. Then $\kappa L$ is his operator $D_{\mathrm{sym}}$ \cite[(2.6)]{Ko1}, with his $z$
equal to our $X$ and the same $q$. By \cite[(2.5)]{Ko1}, the operators $K_0=D_{\mathrm{sym}}$ and $K_1=\chi$ act on the symmetric
Laurent polynomials in $X$, that is, on the polynomials in $\chi$, and there satisfy the relations
\cite[(2.1), (2.2)]{Ko1} with the structure constants \cite[(2.4)]{Ko1}. Dividing these two relations by $-\kappa\hq^2$ and $-\kappa^2\hq^2$ respectively
gives \eqref{eq:zhed}. It remains to pass to our parameters. On each power of $\chi$, both
assertions of the lemma say that finitely many
polynomials in $e_1,e_2,e_3$, $\kappa^{\pm1}$, $q^{\pm1/2}$ vanish (for the first, the coefficients of a remainder modulo
$(1-X^2)(1-qX^2)(q-X^2)$). They vanish when his $q,a,b,c,d$ are complex numbers outside countably many hypersurfaces,
and the tuples $(q^{1/2},\kappa,e_1,e_2,e_3)$ that arise from these are Zariski dense. Hence they vanish identically, for
every $\kappa\in\bbk^\times$.
\end{proof}

By base change, the lemma also holds on $R[\chi]$ for $e_1,e_2,e_3$ in any commutative $\bbk$-algebra $R$.

As with the torus, the Zhedanov relations give a map from Terwilliger's algebra.

\begin{lemma}\label{lem:terwzhed}
Let $\chi,L$ satisfy \eqref{eq:zhed} in an algebra in which $e_1,e_2,e_3$ commute with each other and with
$\chi$ and $L$. Then the assignment $A\mapsto L$, $B\mapsto\chi$, $C\mapsto\bigl(\kappa^{-1}(e_1+q^{-1}e_3)-[L,\chi]_{q^2}\bigr)/[2]$ extends to
a homomorphism from $\Delta_{q^{1/2}}$. It maps $\gamma$ to $\kappa^{-1}(e_1+q^{-1}e_3)$, $\alpha$ to
$q^{-1/2}\kappa^{-1}(e_2+q+\kappa^2)$ and $\beta$ to $q^{-1/2}(e_1+\kappa^{-2}e_3)$.
\end{lemma}
\begin{proof}
Up to notation, this is the computation of \cite[Lemma~2.1]{TeU}, whose parameter $q$ is our $q^{1/2}$. The relations
of $\Delta_{q^{1/2}}$ say that $\alpha,\beta,\gamma$, which are $[2]$ times the analogues of \eqref{eq:delta}, commute with
$A$, $B$, $C$. The image of $C$ is chosen so that the expression for $\gamma$ becomes
$\kappa^{-1}(e_1+q^{-1}e_3)$. Terwilliger's formulas \cite[(2.2), (2.3)]{TeU} express $\alpha$ and $\beta$ through $A$, $B$
and $\gamma$. Their derivation uses only the formula \cite[(2.1)]{TeU} for $C$ and the fact that $\gamma$ commutes with $A$ and $B$.
Both conditions hold for the images, so the formulas apply here as well. By our relations \eqref{eq:zhed}, they give
$q^{-1/2}\kappa^{-1}(e_2+q+\kappa^2)$ and $q^{-1/2}(e_1+\kappa^{-2}e_3)$. All three expressions are polynomials in
$e_1,e_2,e_3$, so they commute with the images of $A$, $B$ and $C$, and the relations of $\Delta_{q^{1/2}}$ hold.
\end{proof}

\section{The algebra \texorpdfstring{$\cA_{q,t}$}{A(q,t)}}\label{sec:aqt}

\subsection{Operators}\label{ssec:ops}

We recall the operators of Arthamonov and Shakirov in our notation. Let $\delta_l^{\pm1}$ send $X_l$ to $q^{\pm1/2}X_l$
and fix the other variables. The genus two Macdonald operators are
\begin{equation}\label{eq:OA}
\OA k=\sum_{a,b=\pm1}C^{a,b}_{i,j}\,\delta_i^a\delta_j^b,\qquad
C^{a,b}_{i,j}=ab\,\frac{(1-tX_kX_i^aX_j^b)(1-tX_k^{-1}X_i^aX_j^b)}{tX_i^aX_j^b(X_i-X_i^{-1})(X_j-X_j^{-1})},
\end{equation}
symmetric in $i$ and $j$. With $x_{ij}$ for $X_k$ and $\hat\delta_{ij}$ for $\delta_k$, the operators $\OA k$ and
$\OB{ij}=X_k+X_k^{-1}$ are those of \cite[(7)--(8)]{AS}.
The algebra $\cA_{q,t}$ \cite[Def.~10, Cor.~14]{AS} is the subalgebra of $\bbk(X_1,X_2,X_3)[\delta_1^{\pm1},\delta_2^{\pm1},\delta_3^{\pm1}]$ generated by the $\OA k$ and $\OB{ij}$, and it preserves $\bbk[\OB{12},\OB{13},\OB{23}]$.

The genus two Macdonald polynomials $\Psi_{j_1,j_2,j_3}\in\bbk[\OB{12},\OB{13},\OB{23}]$ are defined recursively
\cite[(2), (3)]{AS}\footnote{In the arXiv version of \cite{AS}, the two factors with $j_2$ in the denominator of (3)
should have $(b+3)/2$ in place of $(a+3)/2$. Otherwise the recursion gives a $\Psi_{1,1,2}$ that is not an eigenfunction
of $\OA3$.} for $j_l\ge0$ with $|j_1-j_2|\le j_3\le j_1+j_2$ and $j_1+j_2+j_3$ even. They form a
basis of this ring with
\begin{equation}\label{eq:eig}
\OA k\Psi_{j_1,j_2,j_3}=\lambda(j_k)\Psi_{j_1,j_2,j_3},\qquad \lambda(j)=q^{j/2}t+q^{-j/2}t^{-1}
\end{equation}
\cite[Props.~8, 13]{AS}.

\subsection{Arthamonov's presentation}\label{ssec:arth}

The proof of Theorem~\ref{thm:main} starts from this presentation. As in \cite[(5)]{Ar}, let $O_1,\dots,O_6$ be $\OA1$, $\OB{12}$, $\OA2$,
$\OB{23}$, $\OA3$, $\OB{13}$, with indices modulo $6$. The curves of $O_m$ and $O_{m+1}$ meet once, and all other pairs of
the six curves are disjoint
(Figure~\ref{fig:intro}). We call the six pairs $(\OA i,\OB{ik})$ of consecutive generators the \emph{intersecting pairs}.
Arthamonov's generators are $O_1,\dots,O_6$ and
nine $q$-commutators:
\begin{equation}\label{eq:arthgen}
\begin{gathered}
O_{m,m+1}=[O_m,O_{m+1}]_q\quad(1\le m\le6,\ O_{67}=O_{61}),\qquad O_{123}=[O_{12},O_3]_q=[O_{45},O_6]_q,\\
O_{234}=[O_{23},O_4]_q=[O_{56},O_1]_q,\qquad O_{345}=[O_{34},O_5]_q=[O_{61},O_2]_q .
\end{gathered}
\end{equation}
His $106$ relations \cite[Def.~1, Thm.~39]{Ar} are the $102$ entries of his Table~1, three relations listed below it, and
the $q$-Casimir \cite[(8b)]{Ar}, which has degree nine in $O_1,\dots,O_6$. Adding the three equalities in
\eqref{eq:arthgen} gives $109$ relations. Six entries of the table involve $t$. Written uniformly, they are
\begin{equation}\label{eq:artht}
[O_{m+1,m+2},O_{m,m+1}]_{q^2}=[2]\,O_mO_{m+2}-\theta\,O_{m+4}\qquad(1\le m\le6).
\end{equation}
With $(q+1)/q^{1/2}=[2]$ and $(q+t_{AS})/(q^{1/2}t_{AS}^{1/2})=\theta$, his coefficients lie in
$\mathbb Q(q^{1/4})[\theta]$.

\section{Tori and spheres inside \texorpdfstring{$\cA_{q,t}$}{A(q,t)}}\label{sec:pieces}

\subsection{The Casimir of two tori}\label{ssec:casimir}

Each intersecting pair $(\OA i,\OB{ik})$ satisfies the cubic relations \eqref{eq:cubic}, by
\cite[(9d), (9e), Lemma~12]{AS} and a permutation of the variables. So it defines a homomorphism from $\mathbb T$ onto the
torus $\mathbb T_{i,ik}=\langle\OA i,\OB{ik}\rangle$, with $c\mapsto c_{i,ik}=[\OB{ik},\OA i]_q$ and
$\Omega\mapsto\Omega_{i,ik}=\Omega(\OA i,\OB{ik})$.

Let $L_{ij}$ be the Askey--Wilson operator \eqref{eq:L} in $X=X_k$, with $\delta=\delta_k$ and the data
\begin{equation}\label{eq:data}
e_1=t\,\OB{ik}\OB{jk},\qquad e_2=t^2(\OB{ik}^2+\OB{jk}^2-2),\qquad e_3=t^3\,\OB{ik}\OB{jk},\qquad \kappa=q^{-1/2}t^2,
\end{equation}
so that $e_4=t^4$. These are the elementary symmetric functions of the four parameters $tX_i^{\pm1}X_j^{\pm1}$, as the two
elements $X_iX_j^{\pm1}+X_i^{-1}X_j^{\mp1}$ have sum $\OB{ik}\OB{jk}$ and product $\OB{ik}^2+\OB{jk}^2-4$.

\begin{theorem}\label{thm:casimir}
The following identities of difference operators hold.
\begin{enumerate}[label=(\alph*),leftmargin=1.9em,itemsep=1pt]
\item $\Omega_{i,ik}=L_{ij}+[2]=\Omega_{j,jk}$. We write $\Omega_{ij}$ for this operator.
\item $\Omega_{ij}$ commutes with $\OA i,\OA j,\OB{ik},\OB{jk}$. So the tori $\mathbb T_{i,ik}$ and $\mathbb T_{j,jk}$, which
commute elementwise by \cite[(9a)--(9c)]{AS}, share the central element $\Omega_{ij}$.
\item $\OB{ij}$ and $L_{ij}$ satisfy the Zhedanov relations \eqref{eq:zhed} with the data \eqref{eq:data}, that is,
\begin{align*}
[\OB{ij},[\OB{ij},L_{ij}]_{q^2}]_{q^{-2}}&=-[2]^2L_{ij}-\theta\,\OB{ik}\OB{jk}\OB{ij}+[2](\OB{ik}^2+\OB{jk}^2+\theta^2-4),\\
[L_{ij},[L_{ij},\OB{ij}]_{q^2}]_{q^{-2}}&=-[2]^2\OB{ij}-\theta\,\OB{ik}\OB{jk}L_{ij}+[2]\,\theta\,\OB{ik}\OB{jk}.
\end{align*}
\end{enumerate}
\end{theorem}

To deduce the identities in (c) from the action on $\bbk[\OB{12},\OB{13},\OB{23}]$, we use the following lemma.

\begin{lemma}\label{lem:faith}
If a difference operator $D=\sum_{n\in S}c_n\delta^n$, with $S\subset\mathbb Z^3$ finite, $\delta^n=\delta_1^{n_1}\delta_2^{n_2}
\delta_3^{n_3}$ and $c_n\in\bbk(X_1,X_2,X_3)$, is zero on $\bbk[\OB{12},\OB{13},\OB{23}]$, then $c_n=0$ for all $n$. In particular, two elements of $\cA_{q,t}$ that act on this ring in the same way are equal.
\end{lemma}
\begin{proof}
Suppose not, and take such a $D$ with all $c_n\ne0$ and as few terms as possible. A single term $c_n\delta^n$ maps $1$ to $c_n\ne0$, so $D$ has two terms with exponents $m\ne n$.
Take $l$ with $m_l\ne n_l$ and $g=X_l+X_l^{-1}$, one of the generators of the ring. As multiplication by $g$ preserves the ring, the operator
\[
Dg-\delta^n(g)D=\sum_{p\in S}c_p\bigl(\delta^p(g)-\delta^n(g)\bigr)\delta^p
\]
is zero on the ring. Its $p=n$ term vanishes, so it has fewer terms than $D$, while its $p=m$ term is non-zero because
$\delta^m(g)-\delta^n(g)=(q^{m_l/2}-q^{n_l/2})X_l+(q^{-m_l/2}-q^{-n_l/2})X_l^{-1}\ne0$. This contradicts the choice of $D$.
\end{proof}

\begin{proof}[Proof of Theorem~\ref{thm:casimir}]
The idea is to split $\OA i$ into two parts according to the shift of $X_j$ (Step 2). In genus one the product of the two
parts is a multiplication operator, and here it is $L_{ij}$ up to functions of $X_j$ (Step 3). Throughout, $a,b=\pm1$. Recall
that $\OB{ik}=X_j+X_j^{-1}$ and $\OB{jk}=X_i+X_i^{-1}$.

\emph{Step 1. The coefficients.} By \eqref{eq:OA}, $\OA i=\sum_{a,b}C^{a,b}_{j,k}\delta_j^a\delta_k^b$. As
$(1-tX_iZ)(1-tX_i^{-1}Z)=tZ\,(tZ+t^{-1}Z^{-1}-\OB{jk})$ for $Z=X_j^aX_k^b$, we have
\[
C^{a,b}_{j,k}=\frac{tX_j^aX_k^b+t^{-1}X_j^{-a}X_k^{-b}-\OB{jk}}{(X_j^a-X_j^{-a})(X_k^b-X_k^{-b})},\qquad
\sum_bC^{a,b}_{j,k}=\frac{tX_j^a-t^{-1}X_j^{-a}}{X_j^a-X_j^{-a}} .
\]
The second formula holds because the numerators for $b=\pm1$ differ by $(X_k-X_k^{-1})(tX_j^a-t^{-1}X_j^{-a})$.

\emph{Step 2. The elements $c_{i,ik}$ and $\Omega_{i,ik}$.} Put $\OA i^{(a)}=\sum_bC^{a,b}_{j,k}\delta_j^a\delta_k^b$, so that
$\OA i^{(a)}g=g(q^{a/2}X_j)\,\OA i^{(a)}$ for a function $g$ of $X_j$. Hence $c_{i,ik}=q^{-1/4}\sum_aX_j^{-a}\OA i^{(a)}$.
Substitute it into $\Omega_{i,ik}$ and move the functions of $X_j$ to the left. Then the coefficient of
$\OA i^{(a)}\OA i^{(a')}$ is $q^{-1/2}-q^{-aa'/2}X_j^{a-a'}$, which vanishes for $a'=a$. This gives
\begin{equation}\label{eq:casstar}
\Omega_{i,ik}=q^{1/2}\OB{ik}^2+\sum_a\bigl(q^{-1/2}-q^{1/2}X_j^{2a}\bigr)\OA i^{(a)}\OA i^{(-a)} .
\end{equation}

\emph{Step 3. The key identity.} For $a=\pm1$,
\begin{equation}\label{eq:key}
\bigl(q^{-1/2}-q^{1/2}X_j^{2a}\bigr)\OA i^{(a)}\OA i^{(-a)}=\frac{X_j^a}{X_j^a-X_j^{-a}}\bigl(L_{ij}-q^{1/2}X_j^{2a}-q^{-1/2}X_j^{-2a}\bigr).
\end{equation}
Both sides have the form $f_2(\delta_k^2-1)+f_{-2}(\delta_k^{-2}-1)+f_0$ with functions $f_m$, where $f_0$ is the value
on $1$. So it suffices to compare the coefficients of $\delta_k^{2b}$ and the values on $1$.

\emph{The coefficient of $\delta_k^{2b}$.} On the left it comes only from the terms with index $b$ of $\OA i^{(a)}$ and
$\OA i^{(-a)}$. Moving $\delta_j^a\delta_k^b$ past $C^{-a,b}_{j,k}$, written as in \eqref{eq:OA}, fixes $X_j^{-a}X_k^b$ and changes
only the factors $X_j-X_j^{-1}$ and $X_k-X_k^{-1}$ of the denominator. The product of the two terms has numerator
$-\prod_{u,v=\pm1}(1-tX_i^uX_j^vX_k^b)$. We rewrite the factor $q^{-1/2}-q^{1/2}X_j^{2a}$ and the denominator using
\begin{gather*}
q^{-1/2}-q^{1/2}X_j^{2a}=-X_j^a(q^{1/2}X_j^a-q^{-1/2}X_j^{-a}),\\
(X_j-X_j^{-1})(q^{a/2}X_j-q^{-a/2}X_j^{-1})=(X_j^a-X_j^{-a})(q^{1/2}X_j^a-q^{-1/2}X_j^{-a}),\\
t^2X_k^{2b}(X_k-X_k^{-1})(q^{b/2}X_k-q^{-b/2}X_k^{-1})=q^{-1/2}t^2(1-X_k^{2b})(1-qX_k^{2b}).
\end{gather*}
So the coefficient on the left is $X_j^a/(X_j^a-X_j^{-a})$ times
$q^{1/2}t^{-2}\prod_{u,v}(1-tX_i^uX_j^vX_k^b)/\bigl((1-X_k^{2b})(1-qX_k^{2b})\bigr)$. By \eqref{eq:data}, the second factor
is the coefficient of $\delta_k^{2b}$ in $L_{ij}$.

\emph{The value on $1$.} By Step 1, $\OA i^{(-a)}1=(tX_j^{-a}-t^{-1}X_j^a)/(X_j^{-a}-X_j^a)$ is a function of $X_j$, so
\[
\bigl(q^{-1/2}-q^{1/2}X_j^{2a}\bigr)\OA i^{(a)}\OA i^{(-a)}1=\frac{X_j^a}{X_j^a-X_j^{-a}}(tX_j^a-t^{-1}X_j^{-a})
(tq^{-1/2}X_j^{-a}-t^{-1}q^{1/2}X_j^a),
\]
which agrees with the right side applied to $1$, since $L_{ij}1=\kappa+\kappa^{-1}=q^{-1/2}t^2+q^{1/2}t^{-2}$.

\emph{Step 4. Proof of (a).} Sum the key identity over $a$. As
$\sum_aX_j^a/(X_j^a-X_j^{-a})=1$ and $\sum_aX_j^a(q^{1/2}X_j^{2a}+q^{-1/2}X_j^{-2a})/(X_j^a-X_j^{-a})=q^{1/2}(X_j^2+1+X_j^{-2})-q^{-1/2}$,
\eqref{eq:casstar} gives $\Omega_{i,ik}=q^{1/2}(X_j+X_j^{-1})^2+L_{ij}-q^{1/2}(X_j^2+1+X_j^{-2})+q^{-1/2}=L_{ij}+[2]$. By
symmetry in $i$ and $j$, we also have $\Omega_{j,jk}=L_{ij}+[2]$.

\emph{Step 5. Proof of (b).} By Proposition~\ref{prop:torus}(b), $\Omega_{i,ik}$ commutes with $\OA i,\OB{ik}$,
and $\Omega_{j,jk}$ commutes with $\OA j,\OB{jk}$. By (a) the two Casimirs are equal.

\emph{Step 6. Proof of (c).} By \eqref{eq:data}, $L_{ij}$ is the operator \eqref{eq:L} with $R=\bbk[\OB{ik},\OB{jk}]$
and $\chi=\OB{ij}$, acting on $R[\chi]=\bbk[\OB{12},\OB{13},\OB{23}]$. By Lemma~\ref{lem:zhed} and base
change, $\OB{ij}$ and $L_{ij}$ satisfy \eqref{eq:zhed} on this ring, with
\[
\kappa^{-1}(e_1+q^{-1}e_3)=q^{-1/2}(e_1+\kappa^{-2}e_3)=\theta\,\OB{ik}\OB{jk},\qquad
q^{-1/2}\kappa^{-1}(e_2+q+\kappa^2)=\OB{ik}^2+\OB{jk}^2+\theta^2-4 .
\]
Both sides of each relation agree on this ring, so they are equal by Lemma~\ref{lem:faith}.
\end{proof}

The \emph{sphere} $\mathbb S_{ij}$ is the subalgebra generated by $\OB{ik},\OB{jk},\OB{ij},\Omega_{ij}$. It corresponds to
the four-holed sphere $\Sigma_2\smallsetminus(B_{ik}\cup B_{jk})$ (Figure~\ref{fig:pieces} for $\{i,j\}=\{1,2\}$), and
$\Omega_{ij}$ corresponds to the curve $C_{ij}$.

\subsection{The dual sphere}\label{ssec:dual}
A mapping class of \cite{AS} carries $\mathbb S_{ij}$ to a sphere that contains $\OA1,\OA2,\OA3$.

\begin{theorem}\label{thm:dual}
The operators $\OA i$ and $\OA j$ commute with $\OA k$ and with $L_{ij}$, and
\begin{align*}
[\OA k,[\OA k,L_{ij}]_{q^2}]_{q^{-2}}&=-[2]^2L_{ij}-\theta\,\OA i\OA j\OA k+[2](\OA i^2+\OA j^2+\theta^2-4),\\
[L_{ij},[L_{ij},\OA k]_{q^2}]_{q^{-2}}&=-[2]^2\OA k-\theta\,\OA i\OA j L_{ij}+[2]\,\theta\,\OA i\OA j .
\end{align*}
These are the Zhedanov relations of Theorem~\ref{thm:casimir}(c) with
$\OB{ik},\OB{jk},\OB{ij}$ replaced by $\OA j,\OA i,\OA k$.
\end{theorem}

\begin{proof}
The Dehn twists $a_l$ about $A_l$ and $b_{ij}$ about $B_{ij}$ act by automorphisms on the image of $\cA_{q,t}$ in the
$\bbk$-linear endomorphisms of $\bbk[\OB{12},\OB{13},\OB{23}]$ \cite[Defs.~15, 18, Cor.~17, Lemma~19, Thm.~21]{AS}.
By Lemma~\ref{lem:faith}, they act by automorphisms on $\cA_{q,t}$. Their product
$I=a_1\circ b_{12}\circ a_2\circ b_{23}\circ a_3$ shifts the generators cyclically: $I(O_m)=O_{m+1}$
\cite[(15), (16), Prop.~20]{AS}. So $I^3(O_m)=O_{m+3}$, that is, $I^3$ exchanges $\OA k$ and $\OB{ij}$ for each $k$ and maps
$(\OA i,\OB{ik})$ to $(\OB{jk},\OA j)$. By the symmetry of the Casimir of an intersecting pair (\S\ref{ssec:torus}) and
Theorem~\ref{thm:casimir}(a), $I^3(\Omega_{ij})=\Omega(\OB{jk},\OA j)=\Omega(\OA j,\OB{jk})=\Omega_{ij}$. Hence $I^3$ fixes
$L_{ij}$, and applying $I^3$ to the Zhedanov relations of $\mathbb S_{ij}$ gives the two relations of the theorem.
Finally, $\OA i$ and $\OA j$ commute with $\OA k$
by \cite[(9a)]{AS}, and with $L_{ij}$ by Theorem~\ref{thm:casimir}(b).
\end{proof}

The \emph{dual sphere} $\mathbb S^\vee_{ij}=I^3(\mathbb S_{ij})$ is the subalgebra generated by $\OA i,\OA j,\OA k,\Omega_{ij}$.
It corresponds to the four-holed sphere $\Sigma_2\smallsetminus(A_i\cup A_j)$ (Figure~\ref{fig:pieces} for $\{i,j\}=\{1,2\}$).

\subsection{Maps from Terwilliger's algebra}\label{ssec:delta}

The pieces receive maps from Terwilliger's algebra, and these maps bear on \cite[Question~1]{CS}. The three maps of that
question go to the skein algebras of two one-holed tori sharing a boundary curve, and of the four-holed sphere containing
this boundary curve and one curve of each torus. These are the surfaces of $\mathbb T_{1,13}$, $\mathbb T_{2,23}$
and $\mathbb S^\vee_{12}$ in our pictures, whose indices $2$ and $3$ are those of \cite{CS} exchanged. The isomorphism of
\cite[Thm.~5.10]{CS} sends each curve of \cite{CS} to minus the operator with the same subscript (without exchanging $2$ and $3$), mapping these skein algebras to
$\mathbb T_{1,12}$, $\mathbb T_{3,23}$ and $\mathbb S^\vee_{13}$, the images under $I^4$ of $\mathbb T_{2,23}$,
$\mathbb T_{1,13}$ and $\mathbb S^\vee_{12}$.

\begin{proposition}\label{prop:delta}
\begin{enumerate}[label=(\alph*),leftmargin=1.9em,itemsep=1pt]
\item The assignment $A\mapsto\OB{ik}$, $B\mapsto\OA i$, $C\mapsto-c_{i,ik}$ extends to a homomorphism $\Delta_{q^{1/4}}\to\cA_{q,t}$ with image
$\mathbb T_{i,ik}$. It kills $\alpha,\beta,\gamma$ and maps the Casimir element of \cite[Lemma~6.1]{TeU} to $\Omega_{ij}$.
\item The assignment $A\mapsto L_{ij}$, $B\mapsto\OB{ij}$, $C\mapsto\bigl(\theta\,\OB{ik}\OB{jk}-[L_{ij},\OB{ij}]_{q^2}\bigr)/[2]$ extends to a
homomorphism $\Delta_{q^{1/2}}\to\cA_{q,t}$ with image in $\mathbb S_{ij}$. It maps $\alpha$ to $\OB{ik}^2+\OB{jk}^2+\theta^2-4$
and $\beta$ and $\gamma$ to $\theta\,\OB{ik}\OB{jk}$.
\item The same holds with $\OB{ik},\OB{jk},\OB{ij}$ replaced by $\OA j,\OA i,\OA k$, with image in $\mathbb S^\vee_{ij}$.
\end{enumerate}
The maps of (a)--(c) exist for every value $t\ne0$.
\end{proposition}
\begin{proof}
(a) Compose the map of Lemma~\ref{lem:terwtorus} with the homomorphism $\mathbb T\to\cA_{q,t}$ of \S\ref{ssec:casimir}, which maps $\Omega$
to $\Omega_{i,ik}=\Omega_{ij}$. (b) Apply Lemma~\ref{lem:terwzhed} and Theorem~\ref{thm:casimir}(c) to $\chi=\OB{ij}$,
$L=L_{ij}$ and the data \eqref{eq:data} (which commute with $\OB{ij}$, and with $L_{ij}$ by Theorem~\ref{thm:casimir}(b)). The
images of $\alpha,\beta,\gamma$ follow from Step 6 of that proof. (c) The same argument works with Theorem~\ref{thm:dual}.
For the last claim, the operators \eqref{eq:OA} have coefficients that are Laurent polynomials in $t$ over $\mathbb Q(q^{1/4})(X_1,X_2,X_3)$,
and hence so do both sides of the relations used in (a)--(c).
Since these relations hold for generic $t$, they hold for every $t\ne0$.
\end{proof}

\begin{corollary}\label{cor:gen}
For generic $t$,
\[
\OB{12}=[\OA1,[\OB{13},[\OA3,[\OB{23},\OA2]_q]_q]_q]_q .
\]
So the images of the maps of Proposition~\ref{prop:delta} for $\mathbb T_{1,13}$, $\mathbb T_{2,23}$ and $\mathbb S^\vee_{12}$
generate $\cA_{q,t}$, as at $t=q^{1/2}$ \cite[Cor.~2.19]{CS}, and so do any five of the six generators.
\end{corollary}
\begin{proof}
By \cite[Prop.~20]{AS}, $I(\OA3)=\OB{13}$. We compute $I(\OA3)$ twist by twist.
By \cite[(12), (14)]{AS},\footnote{The first denominator in \cite[(12a)]{AS} should read $q^{1/2}-q^{-1/2}$.} the twist of $O_m$ ($a_l$ for $\OA l$, $b_{ij}$ for $\OB{ij}$) fixes $O_m$ and the three generators
commuting with it, and sends each neighbour $O_{m\pm1}$ to $[O_{m\pm1},O_m]_q$. First $a_3$ fixes $\OA3$, $b_{23}$ sends it to
$[\OA3,\OB{23}]_q$, $a_2$ sends this to $[\OA3,[\OB{23},\OA2]_q]_q$, and finally $b_{12}$ and $a_1$ replace $\OA2$ by $[\OA2,[\OB{12},\OA1]_q]_q$.
Hence $\OB{13}=[\OA3,[\OB{23},[\OA2,[\OB{12},\OA1]_q]_q]_q]_q$, and $I^2$ gives the displayed identity. The images of the maps for
$\mathbb T_{1,13}$, $\mathbb T_{2,23}$ and $\mathbb S^\vee_{12}$ contain respectively $\OA1$ and $\OB{13}$, $\OA2$ and $\OB{23}$, and $\OA3$, so by the displayed identity they generate $\cA_{q,t}$.
Applying $I^m$ to the identity expresses each generator in terms of the other five.
\end{proof}

\subsection{Leonard pairs}\label{ssec:leonard}

We show that the dual sphere $\mathbb S^\vee_{ij}$ acts through Leonard pairs on the joint eigenspaces of $\OA i$ and
$\OA j$ in $\bbk[\OB{12},\OB{13},\OB{23}]$. A \emph{Leonard pair} on a finite-dimensional vector space is a pair of
endomorphisms such that each one is diagonal in a basis in which the other is irreducible tridiagonal \cite{Te}. A matrix
is \emph{irreducible tridiagonal} if it is tridiagonal with non-zero entries next to the diagonal. We treat
$\mathbb S^\vee_{12}$, as the other two cases differ by a permutation of the indices $1,2,3$.

Fix $j_1,j_2\ge0$, let $V$ be the span of the $\Psi_{j_1,j_2,j_3}$ with these $j_1$ and $j_2$, and put
\[
d=\min(j_1,j_2),\qquad j_-=|j_1-j_2|,\qquad j_+=\max(j_1,j_2).
\]
By the conditions in \S\ref{ssec:ops}, the index $j_3$ takes the values $j_-+2m$ with $0\le m\le d$. So $V$ has the basis
$\Psi_0,\dots,\Psi_d$, where
$\Psi_m=\Psi_{j_1,j_2,j_-+2m}$.

\begin{theorem}\label{thm:leonard}
For generic $t$, the operators $\OA3$ and $\Omega_{12}$ preserve $V$, and the following hold.
\begin{enumerate}[label=(\alph*),leftmargin=1.9em,itemsep=1pt]
\item The operator $\Omega_{12}|_V$ has the simple eigenvalues $t^2q^{n-1/2}+t^{-2}q^{1/2-n}+[2]$, $0\le n\le d$.
\item The pair $(\OA3|_V,\Omega_{12}|_V)$ is a Leonard pair.
\item There are $\eta_0,\dots,\eta_d\in\bbk^\times$ such that for $0\le n\le d$ the vector $\sum_m\eta_m\,u_n(m)\,\Psi_m$ is
an eigenvector of $\Omega_{12}$ for the eigenvalue of (a) with the same $n$, where
\[
u_n(m)=\sum_{r=0}^n\frac{(q^{-n},\,t^4q^{n-1},\,q^{-m},\,t^2q^{j_-+m};q)_r}{(q,\,t^2,\,t^4q^{j_+},\,q^{-d};q)_r}\,q^r
=R_n(q^{-m}+t^2q^{j_-+m};t^2q^{-1},t^2q^{-1},q^{-d-1},t^2q^{j_+}\,|\,q),
\]
the $q$-Racah polynomial of \cite[(14.2.1)]{KLS}. Here $(a_1,\dots,a_l;q)_r=\prod_{s=0}^{r-1}(1-a_1q^s)\cdots(1-a_lq^s)$.
\end{enumerate}
\end{theorem}

The proof has two ingredients. On $V$ the operators $\OA3$ and $L_{12}=\Omega_{12}-[2]$ satisfy the Zhedanov relations of
Theorem~\ref{thm:dual} with scalar coefficients, and $\OA3$ is diagonal in the basis $(\Psi_m)$. First, two solutions of
these relations are conjugate by a diagonal matrix if one of them has non-zero entries next to the diagonal
(Lemma~\ref{lem:unique}). Second, the Askey--Wilson operator, restricted to $d+1$ points, gives such a solution, and its
eigenvectors there are $q$-Racah polynomials (Lemma~\ref{lem:model}).

Since $q$ and $t$ are independent indeterminates, $t^aq^b\ne1$ unless $a=b=0$. We use this without comment. Put
\[
\kappa=q^{-1/2}t^2,\qquad x_m=tq^{j_-/2+m},\qquad \lambda_m=\lambda(j_-+2m)=x_m+x_m^{-1}\qquad(m\in\mathbb Z).
\]
Then $\OA3\Psi_m=\lambda_m\Psi_m$ by \eqref{eq:eig}, and the eigenvalues in (a) are $\kappa q^n+\kappa^{-1}q^{-n}+[2]$. For
matrices $K$ and $N$ with rows and columns numbered $0,\dots,d$, we consider the relations
\begin{equation}\label{eq:zhedV}
[K,[K,N]_{q^2}]_{q^{-2}}=-[2]^2N+\rho_1K+\rho_0,\qquad
[N,[N,K]_{q^2}]_{q^{-2}}=-[2]^2K+\rho_1N+\rho_2,
\end{equation}
with the scalars $\rho_1=-\theta\,\lambda(j_1)\lambda(j_2)$, $\rho_0=[2]\bigl(\lambda(j_1)^2+\lambda(j_2)^2+\theta^2-4\bigr)$ and
$\rho_2=[2]\,\theta\,\lambda(j_1)\lambda(j_2)$.

\begin{lemma}\label{lem:unique}
Let $y\in\bbk^\times$ be such that $y^2$ is not a power of $q$, and let $K=\mathrm{diag}(\mu_0,\dots,\mu_d)$ with
$\mu_m=yq^m+y^{-1}q^{-m}$.
\begin{enumerate}[label=(\alph*),leftmargin=1.9em,itemsep=1pt]
\item If $N$ is a matrix such that $[K,[K,N]_{q^2}]_{q^{-2}}+[2]^2N$ is diagonal, then $N$ is tridiagonal.
\item If $N$ and $N'$ both satisfy \eqref{eq:zhedV} with this $K$, and the entries of $N'$ next to the diagonal are
non-zero, then $N=\eta N'\eta^{-1}$ for an invertible diagonal matrix $\eta$.
\end{enumerate}
\end{lemma}
\begin{proof}
Define $\mu_m$ by the same formula for all $m\in\mathbb Z$. These numbers are pairwise distinct, as
$\mu_l-\mu_m=(q^l-q^m)(y-y^{-1}q^{-l-m})$. They satisfy $\mu_{m+1}+\mu_{m-1}=(q+q^{-1})\mu_m$ and
$\mu_{m+1}\mu_{m-1}=\mu_m^2+(q-q^{-1})^2$. By these and the expansion after \eqref{eq:zhed}, the $(l,m)$ entry of
$\hq^2\bigl([K,[K,N]_{q^2}]_{q^{-2}}+[2]^2N\bigr)$ is
\begin{equation}\label{eq:entry}
\bigl(\mu_l^2-(q+q^{-1})\mu_l\mu_m+\mu_m^2+(q-q^{-1})^2\bigr)N_{lm}=(\mu_l-\mu_{m+1})(\mu_l-\mu_{m-1})\,N_{lm}.
\end{equation}

(a) For $|l-m|\ge2$ this entry is zero and the factor in front of $N_{lm}$ is non-zero, so $N_{lm}=0$.

(b) By (a) and the first relation, $N$ is tridiagonal. By \eqref{eq:entry}, the $(m,m)$ entry of this relation is
\[
(\mu_m-\mu_{m+1})(\mu_m-\mu_{m-1})\,N_{mm}=\hq^2(\rho_1\mu_m+\rho_0),
\]
which determines $N_{mm}$, as $\mu_m\ne\mu_{m\pm1}$. Put $p_m=N_{m,m+1}N_{m+1,m}$ for $0\le m<d$ and $p_{-1}=p_d=0$. Multiplied by $\hq^2$, the
$(m,m)$ entry of the second relation reads
\[
(\mu_m-\mu_{m-2})\,p_{m-1}+(\mu_m-\mu_{m+2})\,p_m=\hq^2\bigl(\mu_mN_{mm}^2+\rho_1N_{mm}+\rho_2-[2]^2\mu_m\bigr).
\]
As $\mu_m\ne\mu_{m+2}$, the equations for $m=0,\dots,d-1$ determine $p_0,\dots,p_{d-1}$ in turn. The same holds for $N'$,
so $N$ and $N'$ have the same diagonal entries and the same products $p_m$. Since the entries of $N'$ next to the diagonal are non-zero, so are the $p_m$. Hence
$N=\eta N'\eta^{-1}$ for the diagonal matrix $\eta$ with $\eta_0=1$ and $\eta_{m+1}=\eta_mN_{m+1,m}/N'_{m+1,m}$.
\end{proof}

\begin{lemma}\label{lem:model}
Let
\[
A(X)=\frac{(1-x_0X)(1-x_d^{-1}X)(1-t^2x_0^{-1}X)(1-t^2x_dX)}{\kappa\,(1-X^2)(1-qX^2)},
\]
and let $M$ be the tridiagonal matrix with the entries
\[
M_{m,m+1}=A(x_m),\qquad M_{m,m-1}=A(x_m^{-1}),\qquad M_{mm}=\kappa+\kappa^{-1}-A(x_m)-A(x_m^{-1}).
\]
Then $K=\mathrm{diag}(\lambda_0,\dots,\lambda_d)$ and $N=M$ satisfy \eqref{eq:zhedV}, the entries of $M$ next to the
diagonal are non-zero, and $Mu_n=(\kappa q^n+\kappa^{-1}q^{-n})\,u_n$ for $0\le n\le d$, where
$u_n=(u_n(0),\dots,u_n(d))$ as in Theorem~\ref{thm:leonard}(c).
\end{lemma}
\begin{proof}
Substitute $X_1=tq^{j_1/2}$ and $X_2=tq^{j_2/2}$ in $L_{12}$, and write $X=X_3$ and $\chi=X+X^{-1}$. The parameters
$tX_1^{\pm1}X_2^{\pm1}$ of $L_{12}$ become $x_0$, $x_d^{-1}$, $t^2x_0^{-1}$, $t^2x_d$, and the operators $\OB{23}$,
$\OB{13}$ become the scalars $\lambda(j_1)$, $\lambda(j_2)$. So $L_{12}$ becomes the operator
\[
\bar L=A(X)(\delta^2-1)+A(X^{-1})(\delta^{-2}-1)+\kappa+\kappa^{-1}
\]
of the form \eqref{eq:L}. By Lemma~\ref{lem:zhed} and base change, $\bar L$ preserves $\bbk[\chi]$, and as in
Theorem~\ref{thm:casimir}(c) the relations \eqref{eq:zhedV} hold there for $\chi$ and $\bar L$ in place of $K$ and $N$.

Evaluate $f\in\bbk[\chi]\subset\bbk[X^{\pm1}]$ at $X=x_0,\dots,x_d$. Then $(\delta^{\pm2}f)(x_m)=f(x_{m\pm1})$, so
\[
(\bar Lf)(x_m)=A(x_m)\bigl(f(x_{m+1})-f(x_m)\bigr)+A(x_m^{-1})\bigl(f(x_{m-1})-f(x_m)\bigr)+(\kappa+\kappa^{-1})f(x_m).
\]
Here $A$ has no pole at $x_m^{\pm1}$, and the terms with $f(x_{d+1})$ and $f(x_{-1})$ are absent, as $A(x_d)=A(x_0^{-1})=0$.
In terms of the evaluation vector $\mathrm{ev}(f)=(f(x_0),\dots,f(x_d))$, this reads $\mathrm{ev}(\bar Lf)=M\,\mathrm{ev}(f)$, and we also have
$\mathrm{ev}(\chi f)=K\,\mathrm{ev}(f)$. Applying $\mathrm{ev}$ to the relations for $\chi$ and $\bar L$ therefore gives
\eqref{eq:zhedV} for $K$ and $M$ on every vector $\mathrm{ev}(f)$. Every vector is some $\mathrm{ev}(f)$, as the $\lambda_m=\chi(x_m)$ are distinct
(they are the $\mu_m$ of Lemma~\ref{lem:unique} for $y=x_0$). The entries of $M$ next to the diagonal, $A(x_m)$ with $m<d$
and $A(x_m^{-1})$ with $m>0$, are non-zero: the only factor without $t$ in the numerator of $A(x_m)$ is $1-q^{m-d}$, while
in $A(x_m^{-1})$ the factors without $t$ are $1-q^{-m}$ and $1-q^{-j_--m}$.

For the eigenvectors, let $0\le n\le d$ and
\[
P_n=\sum_{r=0}^n\frac{(q^{-n},\,t^4q^{n-1},\,x_0X^{-1},\,x_0X;q)_r}{(q,\,t^2,\,t^4q^{j_+},\,q^{-d};q)_r}\,q^r\in\bbk[\chi].
\]
Up to a constant factor, this is the Askey--Wilson polynomial \cite[(14.1.1)]{KLS} with first parameter $x_0$: the
products of $x_0$ with the other three parameters are $q^{-d}$, $t^2$ and $t^4q^{j_+}$, and the product of all four is
$t^4=q\kappa^2$. Its $q$-difference equation \cite[(14.1.7)]{KLS} reads
$\kappa(\bar L-\kappa-\kappa^{-1})P_n=q^{-n}(1-q^n)(1-\kappa^2q^n)P_n$, that is,
$\bar LP_n=(\kappa q^n+\kappa^{-1}q^{-n})P_n$. This equation is an identity of rational functions of the parameters, valid
here as $(q^{-d};q)_r\ne0$ for $r\le n\le d$. As $x_0x_m^{-1}=q^{-m}$ and $x_0x_m=t^2q^{j_-+m}$, we
have $P_n(x_m)=u_n(m)$, that is, $\mathrm{ev}(P_n)=u_n$. Applying $\mathrm{ev}$ to the equation gives
$Mu_n=(\kappa q^n+\kappa^{-1}q^{-n})u_n$.
\end{proof}

\begin{proof}[Proof of Theorem~\ref{thm:leonard}]
The values $\lambda(0),\lambda(1),\dots$ are pairwise distinct, as
$\lambda(j)-\lambda(j')=(q^{j/2}-q^{j'/2})(t-t^{-1}q^{-(j+j')/2})$. By \eqref{eq:eig}, $V$ is therefore the joint eigenspace of
$\OA1$ and $\OA2$ for the eigenvalues $\lambda(j_1)$ and $\lambda(j_2)$. By Theorem~\ref{thm:dual}, the operators $\OA3$
and $L_{12}$ commute with $\OA1$ and $\OA2$, so they preserve $V$, and their matrices
$K=\mathrm{diag}(\lambda_0,\dots,\lambda_d)$ and $N$ in the basis $(\Psi_m)$ satisfy \eqref{eq:zhedV}. By
Lemma~\ref{lem:model}, so do $K$ and $M$. Hence Lemma~\ref{lem:unique}(b) applies with $y=x_0$, for which $\mu_m=\lambda_m$,
and with $N'=M$. It gives $N=\eta M\eta^{-1}$ for an invertible diagonal matrix $\eta=\mathrm{diag}(\eta_0,\dots,\eta_d)$.

(a), (c) By Lemma~\ref{lem:model}, $N\eta u_n=(\kappa q^n+\kappa^{-1}q^{-n})\,\eta u_n$, and $u_n\ne0$ as $u_n(0)=1$. So
$\sum_m\eta_mu_n(m)\Psi_m$ is an eigenvector of $\Omega_{12}=L_{12}+[2]$ for the eigenvalue
$\kappa q^n+\kappa^{-1}q^{-n}+[2]$. As in the proof of Lemma~\ref{lem:unique} with $y=\kappa$, these $d+1=\dim V$
eigenvalues are pairwise distinct and hence simple.

(b) In the basis $(\Psi_m)$, the operator $\OA3$ is diagonal and $\Omega_{12}$ is irreducible tridiagonal, as
$N=\eta M\eta^{-1}$. It remains to show the same with the roles of the two operators exchanged. By (a), $V$ has a basis $(v_n)$ of eigenvectors of $\Omega_{12}$. Let
$\tilde N=\mathrm{diag}(\kappa q^n+\kappa^{-1}q^{-n})$ and $\tilde K$ be the matrices of $L_{12}$ and $\OA3$ in this basis.
They satisfy \eqref{eq:zhedV}, so $[\tilde N,[\tilde N,\tilde K]_{q^2}]_{q^{-2}}+[2]^2\tilde K=\rho_1\tilde N+\rho_2$ is
diagonal. By Lemma~\ref{lem:unique}(a), applied with $y=\kappa$ and with $\tilde N$, $\tilde K$ in place of $K$, $N$,
the matrix $\tilde K$ is tridiagonal. Suppose that one of the entries of $\tilde K$ next to the diagonal is zero. Then for some $1\le n\le d$
the span of $v_0,\dots,v_{n-1}$ or of $v_n,\dots,v_d$ is invariant under $\OA3$ and $\Omega_{12}$. As the eigenvalues
$\lambda_m$ of $\OA3$ are distinct, this subspace is spanned by some of the $\Psi_m$. Since $\Omega_{12}$ is irreducible
tridiagonal in the basis $(\Psi_m)$, the subspace contains $\Psi_{m\pm1}$ whenever it contains $\Psi_m$. Hence this subspace is $0$ or
$V$, a contradiction.
\end{proof}

\begin{remark}[the numbers $\eta_m$]\label{rem:eta}
By Theorem~\ref{thm:leonard}(c) with $n=0$, where $u_0(m)=1$ for all $m$, the vector $\sum_m\eta_m\Psi_m$ is an
eigenvector of $\Omega_{12}$ for the eigenvalue $\kappa+\kappa^{-1}+[2]$, which is simple on $V$ by (a). So the $\eta_m$
are unique up to a common factor, and with $\eta_0=1$ they are
\begin{equation}\label{eq:eta}
\eta_m=q^mt^{-2m}\,\frac{(q^{-d},\,t^2,\,t^2q^{j_-},\,t^4q^{j_+};q)_m}
{(q,\,t^{-2}q^{1-d},\,q^{j_-+1},\,t^2q^{j_++1};q)_m}\,\frac{(t^2q^{j_-+1};q)_{2m}}{(t^4q^{j_-};q)_{2m}}.
\end{equation}
Equivalently, by comparing factors, $\eta_m=t^{2m}w(m)\,(t^2q^{j_-};q)_{2m}/(t^4q^{j_-};q)_{2m}$, where $w$ is the weight
of \cite[(14.2.2)]{KLS} for the parameters of the $q$-Racah polynomials in (c). For instance, $j_1=j_2=1$ gives
$\eta_1=(1-t^2q)/((1-q)(1+t^2))$. Moreover, $\sum_m\eta_m\Psi_m$ spans $V\cap\bbk[\OB{13},\OB{23}]$ and
is a non-zero multiple of $g_{j_1}(X_2)\,g_{j_2}(X_1)$. So, up to a common factor, $\eta_m$ is the coefficient of
$\Psi_m$ in this product. Here
$g_j(X)=\sum_{r=0}^j(t^2;q)_r(t^2;q)_{j-r}X^{j-2r}/\bigl((q;q)_r(q;q)_{j-r}\bigr)$ is the continuous $q$-ultraspherical
(Rogers) polynomial $C_j\bigl((X+X^{-1})/2;t^2\,|\,q\bigr)$ of \cite[\S14.10.1]{KLS}.

\emph{Sketch of proof.} The proof of Theorem~\ref{thm:leonard} gives
$N=\eta M\eta^{-1}$, where $N$ is the matrix of $L_{12}|_V$ in the basis $(\Psi_m)$. By uniqueness, the $\eta_m$ are
the diagonal entries of this $\eta$ up to a common factor. Hence $\eta_{m+1}/\eta_m=N_{m+1,m}/M_{m+1,m}$ for $0\le m<d$,
and $M_{m+1,m}=A(x_{m+1}^{-1})$ by Lemma~\ref{lem:model}.
To find $N_{m+1,m}$, grade $\bbk[\OB{12},\OB{13},\OB{23}]$ by the total degree. By induction, the recursion
\cite[(2), (3)]{AS} gives the degree $(j_1+j_2+j_3)/2$ and the leading homogeneous term of every $\Psi_{j_1,j_2,j_3}$,
not only of those in $V$. The misprint noted in \S\ref{ssec:ops} does not affect the term of
largest index sum in the recursion. Lemma~\ref{lem:zhed}, \eqref{eq:data} and the expansion of \eqref{eq:L} at $X_3=\infty$
show that $L_{12}$ raises the total degree by at most one. They also give the part of degree $p+1$ of $L_{12}(\OB{12}^p)$
for $p\ge1$. Now compare the parts of degree $j_++m+1$ of both sides of $L_{12}\Psi_m=\sum_lN_{lm}\Psi_l$. On the
right, only $l=m+1$ contributes in this degree, as $N$ is tridiagonal and $\Psi_l$ has degree $j_++l$. As $L_{12}$ is
$\bbk[\OB{13},\OB{23}]$-linear, this gives $N_{m+1,m}$. Multiplying the ratios $\eta_{m+1}/\eta_m$,
starting from $\eta_0=1$, yields \eqref{eq:eta}.

For the last claim, $\delta_3$ fixes $\bbk[\OB{13},\OB{23}]$, so by \eqref{eq:OA} and Step~1 of the proof of
Theorem~\ref{thm:casimir}, $\OA1$ acts on this ring as
$D=\sum_{a=\pm1}(tX^a-t^{-1}X^{-a})(X^a-X^{-a})^{-1}\delta^a$ in $X=X_2$, and $\OA2$ as $D$ in $X=X_1$. The
generating series $\sum_{j\ge0}g_j(X)z^j$ shows that $Dg_j=\lambda(j)g_j$. As $V$ is the joint eigenspace of $\OA1$ and
$\OA2$ for $\lambda(j_1)$ and $\lambda(j_2)$, the product $g_{j_1}(X_2)\,g_{j_2}(X_1)$ is a non-zero element of
$V\cap\bbk[\OB{13},\OB{23}]$. By \eqref{eq:L}, $L_{12}$ acts on this ring as $\kappa+\kappa^{-1}$. Hence
$V\cap\bbk[\OB{13},\OB{23}]$ lies in the eigenspace of $L_{12}|_V$ for $\kappa+\kappa^{-1}$, the line spanned by
$\sum_m\eta_m\Psi_m$. Thus the intersection is this line, and the product spans it.
\end{remark}

\section{The presentation}\label{sec:pres}

\subsection{The relations of Theorem~\ref{thm:main}}\label{ssec:list}

We first restate Theorem~\ref{thm:main} in terms of ideals. Let $F$ be the free $\bbk$-algebra on the six generators.
A \emph{relation} is an element of $F$ that vanishes as an operator. The relations form a two-sided ideal of $F$, and a
list of relations \emph{presents} $\cA_{q,t}$ when it generates this ideal. The $25$ relations of Theorem~\ref{thm:main},
read as left side minus right side, are relations in this sense, with $L$ acting as $L_{12}$: (i) and (ii) by
\cite[(9a)--(9e)]{AS} and \S\ref{ssec:casimir}, (iii) and (iii$'$) by Theorem~\ref{thm:casimir}, and (iv) and (iv$'$) by
Theorem~\ref{thm:dual}. Hence the two-sided ideal $\cG\subset F$
generated by the $25$ relations is contained in the ideal of all relations, and Theorem~\ref{thm:main} says that the two
ideals are equal. In particular $\cG$ then contains the equality $\Omega(\OA2,\OB{23})=\Omega(\OA1,\OB{13})$ of the
Casimirs at $C_{12}$, which is not in the list.

\subsection{The proof of Theorem~\ref{thm:main}}\label{ssec:proof}

By \cite[Thm.~39]{Ar}, Arthamonov's $109$ relations of \S\ref{ssec:arth}, written in the six generators, generate the
ideal of all relations. It therefore suffices to show that they lie in $\cG$. Computing an exact Gröbner basis of $\cG$ is too
costly, as (iii$'$) and (iv$'$) have degree $9$. The proof therefore passes through six intermediate relations
$\mathrm{R6a}_k$, $\mathrm{R6b}_k$ (named as in the scripts), one for each chain of three consecutive curves
(Remark~\ref{rem:twoholed}).
For $k=1,2,3$ and $i<j$ they are
\begin{align*}
\mathrm{R6a}_k&=\OA j\OB{ij}\OA i\OB{ij}-[2]\OB{ij}\OA i\OA j\OB{ij}+\OB{ij}\OA i\OB{ij}\OA j\\
&\qquad+\hq^2\bigl([2]\OA i\OA j-\theta\,\OA k\bigr),\\
\mathrm{R6b}_k&=\OB{ik}\OA k\OB{jk}\OA k-[2]\OA k\OB{jk}\OB{ik}\OA k+\OA k\OB{jk}\OA k\OB{ik}\\
&\qquad+\hq^2\bigl([2]\OB{jk}\OB{ik}-\theta\,\OB{ij}\bigr).
\end{align*}
Let $\cK\subset F$ be the two-sided ideal generated by (i), (ii), (iii) and these six relations.

\begin{proof}
\emph{Step 1. The homomorphism.} By \S\ref{ssec:list}, $\cG$ consists of relations, so the map of the theorem is a
homomorphism. It is surjective, as the six operators generate $\cA_{q,t}$.

\emph{Step 2. Arthamonov's relations lie in $\cK$.} We replace $O_{123},O_{234},O_{345}$ by their first expressions in
\eqref{eq:arthgen}, so that the $109$ relations become elements of $F$ of degree at most $9$. Each of them reduces to $0$
modulo an exact Gröbner basis of $\cK$ over $\mathbb Q(q^{1/4},\theta)$, computed up to degree $9$.

\emph{Step 3. The intermediate relations lie in $\cG$.} Each intermediate relation involves only four generators, so
we can omit one of the other two and work in the free algebra on the remaining five. There are four computations, one
for each row of the table below. In each computation, we keep those of the $25$ relations that do not involve the omitted generator:
the commutations and cubic relations among these five and the two relations of one sphere. Modulo an exact Gröbner
basis of their ideal, computed up to degree $9$, the intermediate relations of the row reduce to $0$.
\begin{center}\small\upshape
\begin{tabular}{@{}lll@{}}
\toprule
omitted generator & relations of the sphere that are kept & intermediate relations obtained\\
\midrule
$\OB{23}$ & (iv), (iv$'$) of $\mathbb S^\vee_{12}$ & $\mathrm{R6a}_2$, $\mathrm{R6a}_3$\\
$\OB{12}$ & (iv), (iv$'$) of $\mathbb S^\vee_{12}$ & $\mathrm{R6a}_1$, $\mathrm{R6a}_2$\\
$\OA2$ & (iii), (iii$'$) of $\mathbb S_{12}$ & $\mathrm{R6b}_1$, $\mathrm{R6b}_3$\\
$\OA3$ & (iii), (iii$'$) of $\mathbb S_{12}$ & $\mathrm{R6b}_1$, $\mathrm{R6b}_2$\\
\bottomrule
\end{tabular}
\end{center}
The omitted generator is never $\OA1$ or $\OB{13}$, which enter $L$.

\emph{Step 4. Conclusion.} By Step 3, $\cG$ contains the intermediate relations and hence $\cK$, so by Step 2 it also
contains Arthamonov's relations. Thus $\cG$ is the ideal of all relations, and the homomorphism is injective.
\end{proof}

\emph{Why reduction to $0$ proves membership.} Each element of a Gröbner basis is a combination of products $urv$,
where $u,v$ are words and $r$ is a generator of the ideal. So an element that reduces to $0$ is such a combination, and
a degree bound can hide membership but cannot create it. As $\theta\in\bbk$ is transcendental over $\mathbb Q(q^{1/4})$,
a reduction to $0$ over
$\mathbb Q(q^{1/4},\theta)$, with $\theta$ a variable, also holds over $\bbk$.

\begin{remark}[two-holed tori]\label{rem:twoholed}
The intermediate relations are relations of two-holed tori (Figure~\ref{fig:twoholed}). The relation $\mathrm{R6a}_k$ is
supported on a neighbourhood of the chain $A_i,B_{ij},A_j$, which is $\Sigma_2$ cut along $A_k$, a torus with two holes.
The scalar $\theta$ in $\mathrm{R6a}_k$ multiplies the operator $\OA k$ of the cut curve. Likewise $\mathrm{R6b}_k$ is
supported on a neighbourhood of the chain $B_{ik},A_k,B_{jk}$, which is $\Sigma_2$ cut along $B_{ij}$. Step 3 derives
each of them from the one-holed tori and one sphere.
\end{remark}

\begin{figure}[ht]
\begin{minipage}[c]{0.5\linewidth}\centering
\begin{tikzpicture}[scale=0.45,font=\scriptsize]
\gtwo \Aone{cA} \Bonetwo{cB} \Atwo{cA} \Athree{cut} \lAone \lAtwo \lBonetwo
\node at (0,-0.62) {$A_3$}; \node[font=\footnotesize] at (0,-2.05) {$\mathrm{R6a}_3$};
\end{tikzpicture}\hfill
\begin{tikzpicture}[scale=0.45,font=\scriptsize]
\gtwo \Bonethree{cB} \Athree{cA} \Btwothree{cB} \Bonetwo{cut} \lAthree{0}
\node[blue!75!black,font=\tiny] at (-1.65,0.4) {$B_{13}$};
\node[blue!75!black,font=\tiny] at (1.65,0.4) {$B_{23}$};
\node[font=\tiny] at (0,0.85) {$B_{12}$}; \node[font=\footnotesize] at (0,-2.05) {$\mathrm{R6b}_3$};
\end{tikzpicture}
\end{minipage}\hfill
\begin{minipage}[c]{0.46\linewidth}
\refstepcounter{figure}\label{fig:twoholed}
{\small Figure~\thefigure. The two-holed tori of $\mathrm{R6a}_3$ and $\mathrm{R6b}_3$. Each is $\Sigma_2$ cut along the
thick black curve, $A_3$ on the left and $B_{12}$ on the right, and contains the chain of three curves of its
relation.\par}
\end{minipage}
\end{figure}

\subsection{Why the dual sphere is needed}\label{ssec:notpieces}

The dual sphere cannot be omitted from Theorem~\ref{thm:main}. To show this, we use the $\mathrm{R6a}_k$ and, for
$k=1,2,3$ and $i<j$, the elements of $F$ (left minus right side):
\begin{align*}
\mathrm{R5a}_k:&\quad \OA i\OA j\OB{ij}-[2]\OA i\OB{ij}\OA j+\OB{ij}\OA i\OA j\\
&\qquad=\OB{jk}\OB{ik}\OA k-[2]\OB{jk}\OA k\OB{ik}+\OA k\OB{jk}\OB{ik},\\
\mathrm{R5b}_k:&\quad \OA i\OB{ij}\OA j-\OA j\OB{ij}\OA i=\OB{jk}\OA k\OB{ik}-\OB{ik}\OA k\OB{jk}.
\end{align*}
They reduce to $0$ modulo the Gröbner basis computed in Step 2 of the proof of Theorem~\ref{thm:main}, so they lie in
$\cK$ and are relations.

\begin{proposition}\label{prop:notpieces}
Let $J\subset F$ be the two-sided ideal generated by all relations in which at most two of $\OA1,\OA2,\OA3$ occur. Its
generators include (i), (ii), the equalities of Casimirs and the relations of Theorem~\ref{thm:casimir}(a), (c), but not the
Zhedanov relations of Theorem~\ref{thm:dual}. Then $\mathrm{R5a}_k,\mathrm{R5b}_k\notin J$ for every $t\ne0$, and
$\mathrm{R6a}_k\notin J$ when $\theta\ne0$. In particular the relations of the tori, the equalities of their Casimirs and the relations of the
spheres $\mathbb S_{ij}$ do not present $\cA_{q,t}$, for any $t\ne0$.
\end{proposition}
\begin{proof}
The idea is that changing the sign of two of the three Macdonald operators preserves relations, while changing the sign
of all three does not.

For $l=1,2,3$ the map $\sigma_l\colon\sum_nc_n\delta^n\mapsto\sum_n(-1)^{n_l}c_n\delta^n$, where $n\in\mathbb Z^3$, is an
automorphism of the algebra of difference operators. By \eqref{eq:OA}, it fixes the $\OB{ij}$ and $\OA l$, which do not
contain $\delta_l$, and it changes the sign of the other two Macdonald operators, whose terms all contain
$\delta_l^{\pm1}$.

Let $\iota$ be the automorphism of $F$ that changes the sign of $\OA1,\OA2,\OA3$. If $r$ is a relation in which $\OA l$
does not occur, then the operator of $\iota(r)$ is $\sigma_l$ applied to the operator of $r$, so $\iota(r)$ is a
relation. Hence $\iota(J)$ consists of relations, and for $r\in J$ the element $(r-\iota(r))/2$ is a relation. It is the
\emph{odd part} of $r$, the sum of its terms with an odd number of factors $\OA1,\OA2,\OA3$. It remains to see that the
odd parts of $\mathrm{R6a}_k$, $\mathrm{R5b}_k$ and $\mathrm{R5a}_k$ are not relations.

The odd part of $\mathrm{R6a}_k$ is $-\hq^2\theta\,\OA k$, which is not a relation when $\theta\ne0$. The odd parts of
$\mathrm{R5b}_k$ and $\mathrm{R5a}_k$ are minus their right sides. To find their coefficients of $\delta_i\delta_j$, move
$\OB{ik}=X_j+X_j^{-1}$ and $\OB{jk}=X_i+X_i^{-1}$ to the left of the term $C^{1,1}_{i,j}\delta_i\delta_j$ of $\OA k$. The
coefficients are
\[
\hq\,C^{1,1}_{i,j}\bigl(X_iX_j^{-1}-X_i^{-1}X_j\bigr)\qquad\text{and}\qquad
-C^{1,1}_{i,j}\bigl((1-q^{-1})X_iX_j^{-1}+(1-q)X_i^{-1}X_j\bigr)
\]
respectively. In the second coefficient, the terms with $X_iX_j$ and $X_i^{-1}X_j^{-1}$ cancel because $1-[2]q^{\pm1/2}+q^{\pm1}=0$.
Both coefficients are non-zero for every $t\ne0$, since $C^{1,1}_{i,j}\ne0$.

Finally, for the last sentence of the proposition, the relations named there are among the generators of $J$, so it
suffices to find a relation outside $J$ for every $t\ne0$. One is $\mathrm{R5b}_1$: up to sign it is \cite[(9f)]{AS}, which
holds for every $t\ne0$ as in the proof of Proposition~\ref{prop:delta}.
\end{proof}

\begin{remark}[neither sphere can be omitted]\label{rem:noomit}
Both spheres are needed in Theorem~\ref{thm:main}, as the relations $\mathrm{R6a}_k$ of \S\ref{ssec:proof} are not
in $J$ for generic $t$.
\begin{enumerate}[label=(\alph*),leftmargin=1.9em,itemsep=1pt]
\item Without (iv), (iv$'$), each remaining relation contains at most two Macdonald operators, so their ideal lies in $J$
and does not contain $\mathrm{R6a}_k$.
\item Without (iii), (iii$'$), consider the automorphism $\tilde I^3$ of $F$ defined by $O_m\mapsto O_{m+3}$, which lifts $I^3$ and therefore
preserves relations. It maps (i) and (ii) to themselves. As $\tilde I^3(L)=\Omega(\OB{23},\OA2)-[2]$, it maps (iv) and (iv$'$)
to relations in which $\OA2$ is the only Macdonald operator. Hence it maps the ideal of (i), (ii), (iv), (iv$'$) into $J$. As
$\tilde I^3(\mathrm{R6b}_k)=\mathrm{R6a}_k\notin J$, this ideal does not contain $\mathrm{R6b}_k$.
\end{enumerate}
Likewise neither (iii) nor (iv) can be omitted from Conjecture~\ref{conj:23}.
\end{remark}

\begin{remark}[Hikami's list]\label{rem:hikami}
In terms of our curves, Hikami's list \cite[Prop.~5.1]{Hi1} has relations of the six tori and of $\mathbb S^\vee_{12}$,
none of $\mathbb S_{12}$, and one mixed relation of the same form as $\mathrm{R5b}_1$. We have not
compared his signs with ours. Modulo two primes, at one value of $(q^{1/4},\theta)$, the ideal of (i), (ii),
(iv), (iv$'$) and $\mathrm{R5b}_1$ contains (iii) and the three $\mathrm{R6b}_k$ (and the Casimir equality at
$C_{12}$). If the first four memberships hold over $\bbk$, these $24$ relations present $\cA_{q,t}$ for generic $t$, as in the proof of
Theorem~\ref{thm:main}. Without $\mathrm{R5b}_1$ none of the $\mathrm{R6b}_k$ is found, as Remark~\ref{rem:noomit}(b) predicts.
\end{remark}

\subsection{A conjecture and questions}\label{ssec:conj}

\begin{conjecture}\label{conj:23}
For generic $t$ the $23$ relations (i)--(iv), without (iii$'$) and (iv$'$), present $\cA_{q,t}$.
\end{conjecture}

As in the proof of Theorem~\ref{thm:main}, it suffices that $\mathrm{R6a}_k$ lies in the ideal of (i), (ii), (iv), and
$\mathrm{R6b}_k$ in that of (i), (ii), (iii). These six memberships are verified modulo the primes $2147483629$ and
$268435399$, with $q^{1/4}$ and $\theta$ specialised to numbers, using Gröbner bases truncated at degree $10$. A Macaulay
matrix closure at degree $10$ modulo $268435399$ recovers these six memberships as well, together with (iv$'$) in the
ideal of (i), (ii), (iv) and (iii$'$) in that of (i), (ii), (iii). None of
these memberships has been computed exactly.

An exact Gröbner computation or a certificate of the six memberships would prove the conjecture. We propose it as a
problem for computer- and AI-assisted work.

\emph{Questions.}
\begin{itemize}[leftmargin=1.6em,itemsep=1pt,topsep=2pt]
\item Do (i)--(iv$'$) present $\cA_{q,t}$ at $t=q^{1/2}$, and how do they compare with Chen's presentation \cite{Chen2}
and Hikami's list? Can the memberships of Remark~\ref{rem:hikami} be proved exactly?
\item Do the maps of Proposition~\ref{prop:delta} agree at $t=q^{1/2}$ with those of \cite[Question~1]{CS}? How does
$\bbk[\OB{12},\OB{13},\OB{23}]$ decompose over the two tori at $C_{12}$?
\item At $t=q^{1/2}$, Cooke and Samuelson find Leonard pairs on the pieces of the decomposition of the handlebody skein
module over the four-holed sphere \cite[Cors.~4.8, 4.11]{CS}. They expect these pairs to have appeared before, for
instance in the paper \cite{NT17} on the universal DAHA of type $(C_1^\vee,C_1)$. Do the Leonard pairs of
Theorem~\ref{thm:leonard} specialise at $t=q^{1/2}$ to those of Cooke and Samuelson, with transition matrices given by
$q$-$6j$ symbols of $U_{q^{1/2}}(\mathfrak{sl}_2)$?
\item How are Hikami's operators \cite{Hi1,Hi3} related to $\cA_{q,t}$ (see \cite[\S1.3]{CS} and \cite[\S7.3]{Ar})?
\end{itemize}

\section{The computations}\label{sec:comp}

The scripts and logs are at \url{https://github.com/Sardanis239/genus-two-daha-presentation}. We used
Singular 4.3.2. The script \nolinkurl{code/presentation/verify.sing} tests the installation: it checks that the variables
of its free algebra do not commute.

\emph{Used in the proof of Theorem~\ref{thm:main}.} The proof uses two exact Singular scripts in
\nolinkurl{code/presentation/}, with logs in \nolinkurl{data/presentation/}: \nolinkurl{arthamonov.sing} for Step 2 and for
$\mathrm{R5a}_k$, $\mathrm{R5b}_k$ of \S\ref{ssec:notpieces} (about $20$ seconds), and \nolinkurl{r6.sing} for Step 3
(about $16$ seconds). Each script includes controls (reductions that must not reach $0$), such as a target relation plus a
constant, or the six entries with $t$ of Arthamonov's Table~1 modulo (i), (ii), (iii) alone. The input of the two
scripts is compared exactly with other transcriptions by \nolinkurl{arthamonov_compare.sing} and
\nolinkurl{r6_compare.sing}. These transcriptions are checked on the operators by \nolinkurl{arth_rels.m} and,
modulo a prime, by \nolinkurl{code/conjecture/opcheck.cpp}.

\emph{Not used in the proofs.} Conjecture~\ref{conj:23} is tested by \nolinkurl{code/conjecture/conjecture_modp.sing}
(Gröbner bases) and \nolinkurl{code/conjecture/closure.cpp} with \nolinkurl{closure_export.sing} (Macaulay closure),
and Remark~\ref{rem:hikami} by \nolinkurl{code/relations/hikami_list.sing}, all modulo primes and with controls.

\bibliographystyle{amsalpha}
\bibliography{glued-daha}

\end{document}